\documentclass[11pt]{amsart}

\usepackage[utf8]{inputenc}
\usepackage[T1]{fontenc}
\usepackage{lmodern}
\usepackage{microtype}
\usepackage{amsmath,amssymb,amsthm,mathtools}
\usepackage{eucal}
\usepackage{mathrsfs}
\usepackage{comment}
\usepackage[centering,bottom=3cm,margin=2.7cm,top=3cm]{geometry}
\usepackage{enumitem}
\setlist[enumerate]{label=\textup{(\roman*)},leftmargin=2.2em,itemsep=3pt,topsep=5pt}
\usepackage{tikz}
\usetikzlibrary{cd}
\usepackage{xcolor}
\usepackage{hyperref}
\usepackage[capitalise,noabbrev]{cleveref}
\usepackage{aliascnt}
\usepackage{etoolbox}

\makeatletter
\@ifpackagelater{cleveref}{2014/01/01}{}{%
  \pretocmd{\cref@thmoptarg}{\let\dth@counter\@empty}{}{}%
}
\makeatother

\newcommand\myshade{85}
\definecolor{linkblue}{RGB}{25,56,96}
\colorlet{mylinkcolor}{violet}
\colorlet{mycitecolor}{green!50!black}
\colorlet{myurlcolor}{linkblue}
\hypersetup{
  linkcolor  = mylinkcolor!\myshade!black,
  citecolor  = mycitecolor!\myshade!black,
  urlcolor   = myurlcolor!\myshade!black,
  colorlinks = true,
  pdftitle = {Forms over nonreal function fields},
  pdfsubject = {Working draft on Lang's conjecture for systems of homogeneous forms},
}

\allowdisplaybreaks[1]

\newcommand{\ssec}{\subsection}

\theoremstyle{plain}
\newaliascnt{theorem}{statement}
\newtheorem{theorem}[theorem]{Theorem}
\aliascntresetthe{theorem}
\newaliascnt{lemma}{statement}
\newtheorem{lemma}[lemma]{Lemma}
\aliascntresetthe{lemma}
\newaliascnt{proposition}{statement}

\aliascntresetthe{proposition}
\newaliascnt{corollary}{statement}

\aliascntresetthe{corollary}
\theoremstyle{definition}
\newaliascnt{definition}{statement}

\aliascntresetthe{definition}
\newaliascnt{example}{statement}

\aliascntresetthe{example}
\theoremstyle{remark}
\newtheorem*{remark}{Remark}

\newcommand{\bbC}{\mathbb C}
\newcommand{\bbP}{\mathbb P}
\newcommand{\bbR}{\mathbb R}

\title[Forms over nonreal function fields]{Forms over nonreal function fields}
\date{\today}
\author{Dario Beraldo}
\begin{document}

\begin{abstract}
We prove Lang's $C_r$ conjecture for nonreal function fields of transcendence
degree $r$ over $\bbR$.
\end{abstract}
\maketitle

\ssec{}

A field is $C_r$ if every form of degree $d\ge1$ in more than $d^r$ variables
has a nontrivial zero. By a theorem of Tsen--Lang, the function field of an
integral complex variety of dimension $r$ is $C_r$ \cite[Theorem~0.8]{Benoist}.
The geometric form of Lang's conjecture predicts the same for $\bbR(B)$ when
$B$ is an integral real variety of dimension $r$ with $B(\bbR)=\varnothing$
\cite[Conjecture~0.9]{Benoist}.

\ssec{}
Lang formulated the conjecture for nonreal function fields over a real closed
field \cite[p.~379]{Lang}. Recall that a field is \emph{nonreal} if $-1$ is a sum
of squares in it. We may pass to a dense smooth open of $B$ without changing
its function field. For smooth $B$, the Artin--Lang theorem gives
$B(\bbR)=\varnothing$ if and only if $\bbR(B)$ is nonreal
\cite[Theorem~1.3(i), (iii) and p.~7]{Becker}, \cite[Corollary~1.4]{Scheiderer}.

\begin{theorem}\label{mainthm:forms}
Let $K$ be a nonreal field finitely generated over $\bbR$, of
transcendence degree $r\ge0$. For $s\ge1$, homogeneous forms
$F_1,\ldots,F_s\in K[T_1,\ldots,T_N]$ of positive degrees $d_1,\ldots,d_s$
have a common zero in $K^N\setminus\{0\}$ if $N>\sum_jd_j^r$.
\end{theorem}

\ssec{}
For $s=1$, Lang proved the odd-degree case \cite[p.~390, Corollary]{Lang}.
For quadratic forms over $\bbR(B)$, the curve case is due to Witt
\cite[Satz~22]{Witt} and the surface case to Benoist \cite[Theorem~0.10]{Benoist}.

\ssec{}

Tsen's proof counts the coefficients of a solution of bounded degree
\cite[proof of Satz~II]{Tsen}. Over $\bbR$, a single equation
$\sum_i x_i^2=0$ can force every $x_i$ to vanish.

\begin{lemma}\label{lem:minimum}
Let $P_1,\ldots,P_s$, with $s\ge1$, be homogeneous polynomial maps
$P_j\colon V\to W_j$ of positive degrees $d_j$ between finite-dimensional
real vector spaces, with $V \neq 0$.
Suppose that for each nonzero $x\in V$ there exist an integer $b\ge0$ and
vectors $w_0,\ldots,w_b\in T_xV\simeq V$ such that
\begin{subequations}\label{eqn:variations}
\begin{align}
  w_0&\ne0, \label{eqn:nonzero-direction}\\
  DP_{j,x}(w_\nu)&=0 \qquad (1\le j\le s,\;0\le\nu\le b), \label{eqn:first-variation}\\
  \sum_{\nu=0}^b D^2P_{j,x}(w_\nu,w_\nu)&=0 \qquad (1\le j\le s). \label{eqn:second-variation}
\end{align}
\end{subequations}
Then the $P_j$ have a common zero in $V\setminus\{0\}$.
\end{lemma}

\begin{proof}
Choose Euclidean inner products and minimize $E=\sum_j\|P_j\|^2$ on the unit
sphere. At a minimum $x \in V$, the derivative $DE_x$ vanishes on $x^\perp$, so
$DE_x=\lambda\langle x,-\rangle$. Differentiating
$E(tx)=\sum_j t^{2d_j}\|P_j(x)\|^2$ at $t=1$ gives
$\lambda=DE_x(x)=2\sum_j d_j\|P_j(x)\|^2$.
Suppose $E(x)>0$, so that $\lambda>0$. Since
$DE_x(w)=2\sum_j\langle P_j(x),DP_{j,x}(w)\rangle$, the condition \eqref{eqn:first-variation}
gives $\lambda\langle x,w_\nu\rangle=0$. Thus each $w_\nu$ belongs to the
tangent space $x^\perp$ of the unit sphere. For $w\in x^\perp$, the curve
$\gamma(t)=(x+tw)/\|x+tw\|$ has $\gamma'(0)=w$ and
$\gamma''(0)=-\|w\|^2x$. Hence
$0\le(E\circ\gamma)''(0)=D^2E_x(w,w)-\lambda\|w\|^2$.
And yet
$$
 \sum_\nu D^2E_x(w_\nu,w_\nu)
  =2\sum_{j,\nu}\|DP_{j,x}(w_\nu)\|^2
   +2\sum_j\Big\langle P_j(x),\sum_\nu D^2P_{j,x}(w_\nu,w_\nu)\Big\rangle=0
$$
by \eqref{eqn:first-variation} and \eqref{eqn:second-variation}, contradicting
$\lambda\sum_\nu\|w_\nu\|^2\ge\lambda\|w_0\|^2>0$. Thus $E(x)=0$.
\end{proof}

\begin{remark}
For $s$ complex homogeneous polynomials in $n>s$ variables, the differentials at $x\ne0$ have a common complex kernel containing $v\ne0$. Thus $v$ and $iv$ satisfy
\eqref{eqn:first-variation}, and $D^2P_{j,x}(iv,iv)=-D^2P_{j,x}(v,v)$ gives
\eqref{eqn:second-variation}. Milnor uses this sign change in \cite[p.~39, Assertion~1 in the proof of Theorem~7.2]{Milnor}.
Over $\bbC$, this minimum argument is Griffiths's calculation for the squared norm of a holomorphic section, applied to $\bigoplus_j\mathcal O(d_j)$ on
$\bbP^{n-1}$ \cite[\S2(h), (2.42)--(2.43)]{Griffiths}.
\end{remark}

\begin{proof}[\normalfont\bfseries Proof of Theorem~\ref{mainthm:forms}]
We proceed in steps.

\smallskip\noindent\emph{Step 0. Choose a projective model.}
Choose an integral projective model $B\subset\bbP^M_{\bbR}$ of $K$ and let $S$ be
its homogeneous coordinate ring. Thus $S$ is a domain generated in degree one
over $S_0=\bbR$.
Put $H(t)=\dim_{\bbR}S_t$. Elements of $K$ are fractions of homogeneous
elements of $S$ of equal degree. For $0\ne z\in S_1$, the grading gives
$\operatorname{Frac}(S)=K(z)$ with $z$ transcendental over $K$. Thus
$\dim S=r+1$, and $z^t\ne0$ gives $H(t)>0$ for $t\ge0$.

\smallskip\noindent\emph{Step 1. Clear denominators.}
Let $-1=\sum_{\nu=1}^b f_\nu^2$ be an expression exhibiting the nonreality of
$K$. Clearing denominators gives $q_0,\ldots,q_b\in S_e$ with $q_0\ne0$ and
\begin{equation}\label{eqn:squares}
  \sum_{\nu=0}^b q_\nu^2=0 \quad\text{in } S_{2e}.
\end{equation}
Likewise, we can clear the denominators in the coefficients of each polynomial
$F_j$. Take for instance $\delta_j\in S_{a_j}\setminus\{0\}$ to be the product
of their denominators. Then $G_j:=\delta_jF_j$ has coefficients in $S_{a_j}$.

\smallskip\noindent\emph{Step 2. Find a solution in degree $m$.}
We claim that the $G_j$ have a common zero in $S_m^N\setminus\{0\}$ whenever
$m\ge e$ and
\begin{equation}\label{eqn:dimension}
N \cdot   H(m-e)
>
\sum_j H(a_j+d_jm-e).
\end{equation}
We apply \cref{lem:minimum} to the polynomial maps $P_j\colon S_m^N\to S_{a_j+d_jm}$
given by $P_j(u)=G_j(u)$.

\emph{Step 2a. Construction of the directions.}
Fix $u\in S_m^N\setminus\{0\}$. We apply Tsen's count to the linearized
equations at $u$. By \eqref{eqn:dimension}, the linear map
$$
 S_{m-e}^N\longrightarrow\bigoplus_j S_{a_j+d_jm-e},\qquad
 v\longmapsto\Big(\sum_{i=1}^N(\partial_iG_j)(u)v_i\Big)_j
$$
has a nonzero kernel vector $v$. Set $w_\nu=q_\nu v\in S_m^N$. Since $q_0\ne0$
and $S$ is a domain, $w_0\ne0$, as required by \eqref{eqn:nonzero-direction}.

\emph{Step 2b. Vanishing of the first derivatives.}
Differentiating in direction $w_\nu$ gives
$$
 DP_{j,u}(w_\nu)=q_\nu\sum_{i=1}^N(\partial_iG_j)(u)v_i=0,
$$
as required by \eqref{eqn:first-variation}.

\emph{Step 2c. Cancellation of the second derivatives.}
Differentiating $G_j(u+tq_\nu v)$ twice at $t=0$ produces a factor $q_\nu^2$.
Summing over $\nu$ gives
$$
 \sum_\nu D^2P_{j,u}(w_\nu,w_\nu)
 =\Big(\sum_\nu q_\nu^2\Big)\sum_{i,\ell=1}^N(\partial_i\partial_\ell G_j)(u)v_iv_\ell=0
$$
by \eqref{eqn:squares}.
This proves \eqref{eqn:second-variation}, so the claim follows from
\cref{lem:minimum}.

\smallskip\noindent\emph{Step 3. Choose $m$ and pass to $K$.}
For large $t$, the Hilbert function $H(t)$ agrees with a polynomial $P(t)$ of
degree $\dim S-1=r$ \cite[Tags 00K1 and 00P6]{Stacks}. Since $H(t)>0$, the
leading coefficient $c$ of $P$ is positive. As a polynomial in $m$, the expression
$P(d_jm+a_j-e)$ has leading term $cd_j^r m^r$, coming from $c(d_jm+a_j-e)^r$. Thus the difference
between the two sides of \eqref{eqn:dimension} is eventually a polynomial in
$m$ with leading coefficient $c(N-\sum_jd_j^r)>0$.
For large $m$, Step~2 gives a common zero $u\ne0$. Choose $u_i\ne0$. By
homogeneity, $u/u_i\in K^N$ is a common zero of the $F_j$, and its $i$-th
coordinate is $1$.
\end{proof}

\ssec{Example} 

On the anisotropic conic $C_0=\{X^2+Y^2+Z^2=0\}\subset\bbP^2_{\bbR}$, the
coordinates give $e=1$. Its coordinate ring is free over $\bbR[X,Y]$ with
basis elements $1$ and $Z$, so $H(t)=2t+1$ for $t\ge0$. For a form of degree $d$ in $d+1$
variables with denominator of degree $a$, the inequality \eqref{eqn:dimension} becomes
$(d+1)(2m-1)>2a+2dm-1$, or $2m>2a+d$. The cleared form $G$ thus has a
nonzero solution in $S_{a+2}^4$ for a cubic in four variables, and in
$S_{a+3}^5$ for a quartic in five variables.

\smallskip\noindent\textbf{AI disclosure.} 
After writing the paper, LLMs were used as simulated referees and to search the literature. They suggested that Tarski's transfer principle, applied
to \cref{lem:minimum}, should recover Lang's conjecture over arbitrary real closed base fields. We have not implemented this in the current version of the paper.

\end{document}